\documentclass[11pt,a4paper]{article}

\usepackage[scale=0.8]{geometry}
\usepackage[skip=5pt plus 1pt minus 1pt]{parskip}
\usepackage[T1]{fontenc}
\usepackage{lmodern}
\usepackage[tt=false]{libertine}
\usepackage{microtype}

\usepackage{mathtools,amssymb,amsthm}
\usepackage{tikz}
\usepackage[affil-sl]{authblk}

\usepackage[maxbibnames=99,giveninits=true,url=false,isbn=false,doi=false]{biblatex}
\renewbibmacro*{in:}{\ifentrytype{article}{}{\printtext{\bibstring{in}\intitlepunct}}}
\DeclareFieldFormat[article]{volume}{\mkbibbold{#1}}
\DeclareFieldFormat[article]{title}{\iffieldundef{doi}{#1}{\href{https://doi.org/\thefield{doi}}{#1}}}

\definecolor{link}{RGB}{20,71,110}
\usepackage[colorlinks,allcolors=link]{hyperref}
\hypersetup{pdftitle={Equal positive critical values for the contact process on a supercritical Galton–Watson tree}}
\usepackage{orcidlink}

\newcommand{\PP}{\mathbb P}
\newcommand{\EE}{\mathbb E}
\newcommand{\TT}{\mathcal{T}}

\newtheorem{theorem}{Theorem}
\newtheorem{lemma}[theorem]{Lemma}
\newtheorem{proposition}[theorem]{Proposition}

\title{Equal positive critical values for the contact process\\ on a supercritical Galton–Watson tree}
\author[ ]{John Fernley \orcidlink{0000-0002-6635-4341}}
\affil[ ]{University of Warwick, Department of Statistics, CRiSM}
\affil[ ]{\normalfont john.fernley@warwick.ac.uk}

\begin{document}
\maketitle
\begin{abstract}
We construct a supercritical Galton--Watson tree with bounded offspring for which the global and local critical values of the contact process are almost surely equal and positive. This answers a question of Pemantle and Stacey~\cite[Problem~5.2]{PS} and refutes Huang's conjecture~\cite[Conjecture~1]{Huang}. We further consider offspring distributions with power-law tails, where the largest degrees on the tree are immunised. For small infection rate and lighter tails, we identify the orders of immunisation at which epidemics appear, a strengthening conjectured by Fernley and Jacob~\cite[Remark~1.3]{FJ} of their main theorem.
\end{abstract}

A rooted Galton--Watson tree $\TT$ is defined by an offspring distribution $D$, from which the root $\circ$ draws its number of children. Each of those children gets a number of children drawn from an independent copy of $D$, and so on iteratively. The contact process infection $(\xi_t)_{t\geq 0}$ on this tree is defined by an infection rate $\lambda\ge0$, and starts with the root infected $\xi_0=\{\circ\}$. At any point in time, each infected vertex recovers at rate one and sends infection to each of its neighbours at rate $\lambda$.

We write $\PP_{\TT}$ and $\EE_{\TT}$ for probability and expectation with $\TT$ fixed, then the probabilities of global and local survival are respectively
\begin{align*}
s_1(\lambda)&=\PP_{\TT}\big(\xi_t\ne\varnothing\text{ for all }t\ge0\big),\\
s_2(\lambda)&=\PP_{\TT}\big(\circ\in\xi_t\text{ for arbitrarily large }t\big)\le s_1(\lambda),
\end{align*}
and because $s_1$ and $s_2$ are necessarily non-decreasing in $\lambda$ we can define the critical parameters
\begin{align*}
\lambda_1&=\sup\left\{ \lambda : s_1(\lambda)=0
\right\},\\
\lambda_2&=\sup\left\{ \lambda : s_2(\lambda)=0 \right\}.
\end{align*}

Pemantle and Stacey~\cite[pp.~1584--1585]{PS} found that $\lambda_1<\lambda_2$ for laws on $\{50,729\}$ and asked in~\cite[Problem~5.2]{PS} whether equality can hold for a bounded offspring law of mean greater than one.

\vfill

\begin{theorem}\label{thm:main}
Fix \(\varepsilon,\delta>0\), \(M<\infty\) and \(\alpha>1\). There exist \(a,b,K_0>0\) such that for every integer \(K\ge K_0\) and every offspring law \(D\) supported on \(\{0,\ldots,K\}\) satisfying
\[
    \EE D\ge 1+\varepsilon,\qquad
    \EE (D^{1+\delta})\le M,\qquad
    \PP(D\ge K/2)\ge K^{-\alpha}
\]
we have almost surely on the event that $\TT$ is infinite
\[
    a\,\frac{\log K}{\sqrt K}
       \le \lambda_1(\TT)=\lambda_2(\TT)
       \le b\,\frac{\log K}{\sqrt K}.
\]
\end{theorem}
\clearpage

The upper bound on $\lambda_2$ is already implicit in Pemantle's proof of Theorem~3.2~\cite[pp.~2109--2110, (11)]{Pemantle}, using vertices with at least $K/2$ children. Theorem~\ref{thm:main} gives the matching lower bound on $\lambda_1$ and proves equality. For trees without leaves, the contact process dies out at the common critical value by~\cite[Theorem~1.4]{Huang}.

There has been considerable research on the contact process on Galton--Watson trees, driven in part by epidemic modelling on scale-free networks. The local limit of a scale-free configuration model is a Galton--Watson tree with a modified offspring law at the root~\cite[Lemma~2.4]{BNNS}.

If $\EE D\le1$ and $D\not\equiv1$, the tree is almost surely finite, so $\lambda_1=\lambda_2=\infty$~\cite[Proposition~1.1]{PS}. The exceptional law $D\equiv1$ gives the half-line $\mathbb N$, where $\lambda_1=\lambda_2\approx 1.65$~\cite[Section~1, comment~2]{BSV}.

Suppose now that $\EE D>1$ and condition on the tree being infinite. Both critical values are then almost surely constant~\cite[p.~3900]{NNS}, and $\lambda_1\le\lambda_2\le\lambda_2(\mathbb N)$. The offspring tail determines whether the critical values vanish: Huang and Durrett~\cite[Theorem~1.4]{HD} proved that $\lambda_1=\lambda_2=0$ for subexponential offspring laws, that is, when $\EE e^{tD}=\infty$ for every $t>0$. In the complementary case, Bhamidi, Nam, Nguyen and Sly~\cite[Theorem~1]{BNNS} proved that $\lambda_1>0$ whenever the law has an exponential tail.

Only in this last case can there be a phase of weak survival, $\lambda_1<\lambda<\lambda_2$, in which the infection can survive but almost surely visits the root only finitely often. The conjecture of Huang~\cite[Conjecture~1]{Huang} that all such trees without leaves have an intermediate phase would have been the symmetrical answer, but from the bounded support counterexample of this article it seems the existence of an intermediate phase cannot be classified by tail decay.  It remains open to characterise the laws in this class that admit weak survival.

\subsection*{Targeted immunisation}

Fernley and Jacob~\cite{FJ} studied the effect of immunising vertices with more than $K$ children. For supercritical offspring laws with $\PP(X\ge k)\sim \beta k^{2-\tau}$ they found that the scale of the immunisation threshold as $\lambda\downarrow0$ is
\[
 \begin{cases}
     \lambda^{-1/(3-\tau)} & 2<\tau\le5/2,\\
     \lambda^{-2}\log(1/\lambda) & 5/2<\tau\le3,\\
     \lambda^{-2}\log^2(1/\lambda) & \tau>3.
 \end{cases}
\]
For $K$ above a sufficiently large multiple of this scale, the survival probability is comparable to that without immunisation. Below a sufficiently small multiple, Fernley and Jacob proved extinction for $2<\tau\le5/2$ and obtained smaller-than-polynomial upper bounds on the survival probability for $\tau>5/2$. Theorem~\ref{thm:immunisation} below gives almost sure extinction in the remaining two cases, with additional conclusions on local survival.

\begin{theorem}\label{thm:immunisation}
Let $X$ be a nonnegative integer-valued random variable with $\EE X>1$ and $\PP(X\ge k)\sim \beta k^{2-\tau}$ for some $\beta>0$ and $\tau>5/2$. In a Galton--Watson tree with offspring law $X$, remove all vertices with more than $K$ children. Let $\TT$ be the remaining component of $\circ$, taken to be empty if $\circ$ is removed. For all sufficiently large $K$, almost surely on the event that $\TT$ is infinite:
\begin{itemize}
\item if $\,5/2<\tau<3$, $ \lambda_1(\TT)\asymp\lambda_2(\TT)\asymp\sqrt{\frac{\log K}{K}}$ but $\lambda_1(\TT)<\lambda_2(\TT)$;
\item if $\tau=3$, $\lambda_1(\TT)=\lambda_2(\TT)\asymp \sqrt{\frac{\log K}{K}}$;
\item if $\tau>3$, $\lambda_1(\TT)=\lambda_2(\TT)\asymp \frac{\log K}{\sqrt K}$.
\end{itemize}
\end{theorem}

\subsection*{Proof overview}
For the upper bound on $\lambda_2$ in Theorem~\ref{thm:main} we ask how the infection can get from the middle of one chain of stars to the middle of another. Call a vertex with at least $K/2$ children a \emph{hub}. We form a chain of stars from a path of $2r+1$ hubs by keeping $\lceil K/2\rceil-3$ extra children of each hub as leaves. A prescribed chain occurs at any given vertex with probability $\PP(D\ge K/2)^{2r+1}\ge K^{-\alpha(2r+1)}$. Since the expected number of vertices grows exponentially with depth, a depth of order $r\log K$ suffices to compensate for the rarity of the chains.

Now start the infection at the middle hub of the first chain. At rates of order $(\log K)/\sqrt K$, the comparison with oriented percolation in Lemma~\ref{lem:returns} gives us at least $\exp(c\lambda^2Kr)$ opportunities to start a crossing, for some $c>0$. To see how many attempts we need, consider a single crossing along a prescribed route. Each edge costs a factor of order $\lambda$ in the probability of success. The route has length of order $r\log K$, so comparing the logarithm of the number of attempts with the logarithmic cost of a single crossing suggests the balance
\[
    \lambda^2Kr\asymp r\log K\log(1/\lambda),
    \qquad\text{hence}\qquad
    \lambda\asymp\frac{\log K}{\sqrt K}.
\]
Proposition~\ref{prop:local} shows that we can indeed connect the chains and obtain local survival at a rate of this order.

For the lower bound on $\lambda_1$ we estimate the expected time that each vertex spends infected. A detour into a side branch costs a factor of $\lambda^2$, since the infection has to cross the same edge once to enter the branch and once to return. At a vertex with $d$ children the combined effect of these detours is an exponential factor $e^{\lambda^2d}$ in our estimate for transmission.

At $\lambda=a\log K/\sqrt K$ the hubs are rare, but the exponential factor is so large there that their contribution to the average grows faster than any power of $K$. We therefore take a fractional moment, raising the expected occupation time to a power $t$ before averaging over the tree.

The smaller we take $t$, the less the exponential factor grows with $d$. On the other hand, the factor $\lambda$ for crossing an edge becomes $\lambda^t$, which we also want to keep small. We can meet both requirements by taking $t\asymp1/\log K$. This reduces the largest exponent $t\lambda^2K$ to order $\log K$, so for small enough $a$ the $(1+\delta)$th moment of $D$ suffices to control the average (Lemma~\ref{lem:extinction}).

To show that the critical values coincide, suppose that $\lambda>\lambda_1$. Starting from a child reserved for the search, we use Lemma~\ref{lem:block} to choose targets from the tree alone. After $j$ steps we have $\kappa^j$ targets in expectation for some $\kappa>1$. There is a common time at which each of these targets has probability at least $\kappa^{-2j}$ of being infected. 

Thus we can search for the next chain at a logarithmic cost of only $O(r\log K)$. Even at the rate in our lower bound, the logarithm of the number of attempts is of order $r(\log K)^2$. This saving of a factor of $\log K$ lets us apply Pemantle's return argument~\cite[pp.~2109--2110]{Pemantle} to obtain local survival at every $\lambda>\lambda_1$, proving equality.

\section{Lower bound on the critical value}\label{sec:ext}
Let $\sigma$ be the extinction time of the contact process started from the root alone. For a vertex with $d$ children put
\[
 B_d\coloneqq\lambda\sqrt{1+\lambda^2d}\,e^{\lambda^2 d}.
\]
The first expectation below controls transmission to children. The second controls the effect of excursions back to the parent.

\begin{lemma}\label{lem:criterion}
Suppose $0\le D\le K$, $0<\lambda\le1/4$ and $0<t\le2$. If, for a sufficiently small absolute constant $c_0>0$,
\begin{equation}\label{eq:criterion}
  \EE[D B_D^t]\le c_0,\qquad
  K\EE\min\{B_D^2-\lambda^2,B_D^t\}\le c_0,
\end{equation}
then there is no local survival. If also $t\le1$, then $\EE[(\EE_{\TT}\sigma)^t]<\infty$ and the process dies out almost surely.
\end{lemma}

We need to control the time spent infected throughout the tree. When bounding the time at a parent, however, we need only account for infections in a child tree that can return to the parent. For some child trees we allow a fresh independent copy at every infection attempt and record the time of its last return. For the others we keep a single copy, so repeated attempts at an occupied child have no effect.

\subsection{Returns from a finite branch}
We use the Harris construction throughout. All recovery and arrow clocks are independent of one another and of the tree. The quenched law $\PP_{\TT}$ averages over the clocks and any auxiliary randomness. We write $(x,t)\leadsto(y,u)$ if there is a path from $(x,t)$ to $(y,u)$ that runs forwards in time, follows infection arrows and crosses no recovery mark.

On a fixed finite tree $\TT$ write
\[
   G_{\TT}(x,y)\coloneqq \int_0^\infty
      \PP_{\TT}\big((x,0)\leadsto(y,s)\big)\,\mathrm ds.
\]
For a branch $B$ rooted at $b$, start the ordinary process on $B$ from $b$ alone. Record the times when $b$ sends infection along an independent rate-$\lambda$ edge to its parent, with no feedback from the parent. Let $L_B$ be the last such time, or zero if there is none.

\begin{lemma}\label{lem:last}
We have
\[
   \EE_B L_B\le\lambda\sum_{y\in B}G_B(b,y)^2.
\]
Also, if $B$ is attached to a vertex $v$ of $\TT$ by the edge $vb$ and $\circ\notin B$, then
\[
       G_{\TT}(\circ,y)\le \lambda G_{\TT}(\circ,v)G_B(b,y)
       \qquad (y\in B).
\]
\end{lemma}
\begin{proof}
The last recorded time is at most the sum of all recorded times. Conditional on the process in $B$, the recording clock runs at rate $\lambda$ whenever $b$ is infected. For $0<u<s$ every path from $(b,0)$ to $(b,s)$ passes through some $(y,u)$. We integrate over $u$, set $t\coloneqq s-u$ and take a union bound over $y$ to get
\begin{align*}
   \EE_B L_B
   &\le \lambda\int_0^\infty s\,\PP_B\big((b,0)\leadsto(b,s)\big)\,\mathrm ds\\
   &= \lambda\int_0^\infty\!\!\int_0^\infty
      \PP_B\big((b,0)\leadsto(b,u+t)\big)\,\mathrm dt\,\mathrm du\\
   &\le \lambda\sum_{y\in B}\int_0^\infty\!\!\int_0^\infty
      \PP_B\big((b,0)\leadsto(y,u)\leadsto(b,u+t)\big)\,\mathrm dt\,\mathrm du\\
   &= \lambda\sum_{y\in B}G_B(b,y)G_B(y,b)
     =\lambda\sum_{y\in B}G_B(b,y)^2.
\end{align*}
The connections before and after $u$ are independent, and time reversal gives $G_B(y,b)=G_B(b,y)$.

For the second assertion we decompose paths at their last entry into $B$, as in the proof of~\cite[Corollary~5.2]{FJ}. Here we count occupation time at $y$ in place of infections at a sink. Let $N$ count the arrows $v\to b$ sent while $v$ is infected, so $\EE_{\TT} N=\lambda G_{\TT}(\circ,v)$. At the $i$th such arrow start a process from $b$ alone using the same Harris diagram restricted to $B$. Let $X_i$ be its total occupation time at $y$.

Every path from $(\circ,0)$ to $(y,s)$ stays in $B$ after its last entry, so the $X_i$ cover all occupation time at $y$, possibly with overlap. Given the history up to the $i$th arrow, $X_i$ has mean $G_B(b,y)$ by independence of future clock increments. Hence
\[
   G_{\TT}(\circ,y)\le \EE_{\TT}\sum_{i=1}^{N}X_i
   =\sum_{i\ge1}\PP_{\TT}(N\ge i)G_B(b,y)
   =\lambda G_{\TT}(\circ,v)G_B(b,y).
   \qedhere
\]
\end{proof}

\subsection{An upper bound for occupation times}
On a recursively chosen core we apply the rule for suppressing root recoveries from the proof of~\cite[Lemma~3.3]{BNNS} at each vertex. Nguyen and Sly~\cite[Section~5.1]{NS} distinguish infections that send an arrow before recovery. Here we account for each excursion into a discarded branch by protecting its parent until the last return.

Keep a connected set of vertices containing $\circ$, called the core. Each component outside the core is a discarded branch attached to a unique core vertex. We will choose the core recursively. For now fix it and start the following process from $\circ$ alone.
\begin{itemize}
\item Use the ordinary infection arrows within the core. For each discarded branch $B$ at $v$, give $v$ a rate-$\lambda$ clock with independent marks distributed as $L_B$. A ring at time $s$ while $v$ is occupied protects $v$ until time $s+L_B$, using the fresh mark at that ring.
\item Ignore a recovery mark at a protected vertex or at a vertex with any occupied child in the core. All other recoveries take effect.
\end{itemize}
All driving clocks and marks are independent. Occupied vertices have all their ancestors occupied. In particular the root stays occupied until the process empties. Write $S_{\TT}$ for the mean time until then and $U_{\TT}(y)$ for the expected occupation time of a core vertex $y$ in this process. Thus $U_{\TT}(\circ)=S_{\TT}$.

\begin{lemma}\label{lem:domination}
For every core vertex $y$ we have $G_{\TT}(\circ,y)\le U_{\TT}(y)$.
\end{lemma}
\begin{proof}
We use independent copies at successive entries, as in \cite[Definition~2.3 and Remark~2.4]{FJ}. Share the core clocks and give each arrow $v\to b$ into a discarded branch $B$ an independent Harris diagram on $B$, including exits to $v$. For an arrow at time $s$, take the protection mark $L_B$ from the process started at $(b,s)$ in this diagram.

In the ordinary process each infection in $B$ inherits its entry arrow's diagram and uses the recovery and outgoing clocks at its site in that diagram until it recovers. This preserves the rates since the choice uses only the past.

Write $\eta_t$ for the occupied set in the protected process. A first failure of domination on the core could only occur on a return to $v$ at time $t$ from an entry at time $s<t$. But $v\in\eta_s$ by domination at entry, and $t-s\le L_B$ by construction, so $v\in\eta_t$. Hence for every core vertex $y$,
\[
   G_{\TT}(\circ,y)
   =\EE_{\TT}\int_0^\infty \mathbf 1_{\{y\in\xi_t\}}\,\mathrm dt
   \le \EE_{\TT}\int_0^\infty \mathbf 1_{\{y\in\eta_t\}}\,\mathrm dt
   =U_{\TT}(y).
   \qedhere
\]
\end{proof}

Let $\TT_1,\ldots,\TT_d$ be the child trees and let $I$ index the children kept in the core, each with its inherited core. Put
\[
   g_i\coloneqq
   \begin{cases}
     1+\lambda S_{\TT_i} & i\in I,\\
     \exp(\lambda\EE_{\TT_i}L_{\TT_i}) & i\notin I.
   \end{cases}
\]

\begin{lemma}\label{lem:busy}
The mean $S_{\TT}$ is finite, and
\begin{equation}\label{eq:busy}
    S_{\TT}=\prod_i g_i,\qquad
    U_{\TT}(y)=S_{\TT}\,\frac{\lambda U_{\TT_i}(y)}{g_i}
          \quad (i\in I,\ y\text{ in the core of }\TT_i).
\end{equation}
\end{lemma}
\begin{proof}
The product for $S_{\TT}$ in~\eqref{eq:busy} follows the calculation in~\cite[(3.3)--(3.5)]{BNNS} and~\cite[Proposition~4.1]{NNS}. The factors for $i\notin I$ account for protection from discarded branches.

Induct on the height, with $S_{\TT}=1$ for a leaf. Hold $\circ$ occupied forever, starting with all children vacant and no protected vertices. Each retained child alternates independently between an exponential wait of mean $1/\lambda$ and an occupied period of mean $S_{\TT_i}$, since further arrivals while occupied have no effect. The cycles have finite mean by induction, and thus the renewal theorem gives
\[
   \PP_{\TT}(i\text{ vacant at }s)\longrightarrow
   \frac{1/\lambda}{1/\lambda+S_{\TT_i}}=\frac1{g_i}.
\]

Let $E_s$ be the event that $\circ$ is unprotected and all retained children are vacant at time $s$. For $i\notin I$, the rings at times $u<s$ with marks exceeding $s-u$ protect $\circ$ at $s$. By thinning, their number is Poisson with mean
\[
 \lambda\int_0^s\PP_{\TT_i}(L_{\TT_i}>s-u)\,\mathrm du
 =\lambda\EE_{\TT_i}\min(L_{\TT_i},s).
\]
These counts are independent of one another and of the retained children. Hence
\[
  \PP_{\TT}(E_s)=
  \exp\!\left(-\lambda\sum_{i\notin I}\EE_{\TT_i}\min(L_{\TT_i},s)\right)
  \prod_{i\in I}\PP_{\TT}(i\text{ vacant at }s)
  \longrightarrow \prod_i g_i^{-1}.
\]

Let $N(t)$ count the recovery marks at $\circ$ at times $s\le t$ for which $E_s$ holds. At each such mark the system is back in its initial state, and these are stopping times since protection lengths are revealed at birth. The gaps are thus independent copies of the lifetime with $\circ$ free to recover. By the elementary renewal theorem and independence of the rate-one recovery clock,
\[
   \frac1{S_{\TT}}
   =\lim_{t\to\infty}\frac{\EE_{\TT} N(t)}t
   =\lim_{t\to\infty}\frac1t\int_0^t\PP_{\TT}(E_s)\,\mathrm ds
   =\prod_i g_i^{-1}>0.
\]
The first equality also holds when $S_{\TT}=\infty$, since truncating the gaps can only increase $N(t)$.

Finally, as in the proof of~\cite[Proposition~5.2]{NNS}, we compare root and child cycles. Here we compute the long-run occupied fraction at $y$ in two ways, giving
\[
   \frac{U_{\TT}(y)}{S_{\TT}}=\frac{U_{\TT_i}(y)}{1/\lambda+S_{\TT_i}}
                    =\frac{\lambda U_{\TT_i}(y)}{g_i}.
   \qedhere
\]
\end{proof}

\subsection{Choosing the core}
Extend $U_{\TT}$ to vertices $y$ in a discarded branch $B$ rooted at $b$ and attached to a core vertex $v$ by setting
\[
    U_{\TT}(y)\coloneqq \lambda U_{\TT}(v)G_B(b,y).
\]
By Lemmas~\ref{lem:last} and~\ref{lem:domination}, the expected occupation time in the ordinary process satisfies
\[
   G_{\TT}(\circ,y)\le U_{\TT}(y)\qquad(y\in \TT).
\]
Put
\[
   V_{\TT}\coloneqq\sum_{y\in \TT} U_{\TT}(y)^2,
   \qquad\text{so that}\qquad S_{\TT}=U_{\TT}(\circ)\le\sqrt{V_{\TT}}.
\]
We choose the core and compute $V_{\TT}$ recursively, starting at the leaves. If $\TT=\{\circ\}$, its core is $\{\circ\}$ and $V_{\TT}=1$. Otherwise, suppose we have already chosen the core of each child tree $\TT_i$ and computed $V_{\TT_i}$. Set
\[
   x_i\coloneqq \lambda\sqrt{V_{\TT_i}},\qquad
   I\coloneqq \{i:x_i>1/2\}.
\]
To form the core of $\TT$, join $\circ$ to the core of each $\TT_i$ with $i\in I$. For $i\notin I$, treat the whole of $\TT_i$ as a single discarded branch at $\circ$. For fixed $\lambda$, this determines $U_{\TT}$ and hence $V_{\TT}$ from the tree alone.

Put $Y_{\TT}\coloneqq1+12\lambda^2(V_{\TT}-1)$ and $Y_i\coloneqq Y_{\TT_i}$. Here $V_{\TT}\ge1$ since the root stays occupied at least until its first recovery mark. Subtracting one accounts for this initial occupation separately from the contribution of descendants.

\begin{lemma}\label{lem:product}
For $0<\lambda\le1/4$ and $d$ children of the root,
\begin{align}
    \lambda^2 V_{\TT}&\le B_d^2\prod_i Y_i,\label{eq:product}\\
    U_{\TT}(y)&\le 2 B_d U_{\TT_i}(y)\prod_{j\ne i}\sqrt{Y_j}
          \qquad(y\in \TT_i).\label{eq:transmit}
\end{align}
\end{lemma}
\begin{proof}
For $y\in \TT_i$ we have
\begin{equation}\label{eq:child}
 U_{\TT}(y)\le \lambda S_{\TT} U_{\TT_i}(y)
 \begin{cases}
    1/g_i & i\in I,\\
    1 & i\notin I.
 \end{cases}
\end{equation}
For $i\in I$ this is equality by~\eqref{eq:busy}. It extends to discarded branches within $\TT_i$ since the same factor multiplies the occupation time at the attachment vertex. For $i\notin I$, writing $\circ_i$ for the root of $\TT_i$, we have
\[
 U_{\TT}(y)=\lambda S_{\TT} G_{\TT_i}(\circ_i,y)\le\lambda S_{\TT} U_{\TT_i}(y).
\]

Squaring~\eqref{eq:child} and summing, including $U_{\TT}(\circ)=S_{\TT}$, gives
\[
 V_{\TT}\le S_{\TT}^2\left(1+\sum_{i\in I}\frac{x_i^2}{g_i^2}
                         +\sum_{i\notin I}x_i^2\right).
\]
For each $i\notin I$ write $x_i^2=\lambda^2+(x_i^2-\lambda^2)$. The remainder is nonnegative since $V_{\TT_i}\ge1$, and the copies of $\lambda^2$ sum to at most $d\lambda^2$. Using $1+\sum_i a_i\le\prod_i(1+a_i)$ for $a_i\ge0$ and~\eqref{eq:busy}, we obtain
\begin{equation}\label{eq:factor}
\begin{aligned}
 V_{\TT}&\le (1+d\lambda^2)S_{\TT}^2
       \prod_{i\in I}\left(1+\frac{x_i^2}{g_i^2}\right)
       \prod_{i\notin I}(1+x_i^2-\lambda^2)\\
    &=(1+d\lambda^2)\prod_{i\in I}(g_i^2+x_i^2)
       \prod_{i\notin I}\big[g_i^2(1+x_i^2-\lambda^2)\big].
\end{aligned}
\end{equation}
For $i\in I$ we have $g_i=1+\lambda S_{\TT_i}\le1+x_i$ and $x_i>1/2$, so
\[
 g_i^2+x_i^2\le1+2x_i+2x_i^2\le1+6x_i^2
 \le1+12(x_i^2-\lambda^2)=Y_i.
\]
For $i\notin I$, Lemma~\ref{lem:last} gives
\[
 \log g_i=\lambda\EE_{\TT_i}L_{\TT_i}
 \le\lambda^2\sum_{y\in \TT_i}G_{\TT_i}(\circ_i,y)^2
 \le\lambda^2 V_{\TT_i}=x_i^2.
\]
Applying $e^{2x}(1+x)\le e^{3x}\le1+6x$ at $x=x_i^2-\lambda^2\in[0,1/4]$ gives
\[
 g_i^2(1+x_i^2-\lambda^2)
 \le e^{2\lambda^2}\big(1+6(x_i^2-\lambda^2)\big)
 \le e^{2\lambda^2}Y_i.
\]
Substituting both bounds into~\eqref{eq:factor} gives
\[
 \lambda^2 V_{\TT}\le\lambda^2(1+d\lambda^2)e^{2d\lambda^2}\prod_iY_i
 =B_d^2\prod_iY_i,
\]
proving~\eqref{eq:product}.

Finally $g_j\le e^{\lambda^2}\sqrt{Y_j}$ in both cases. In~\eqref{eq:child} the factor $g_i$ in $S_{\TT}$ cancels for $i\in I$, while for $i\notin I$ it is at most $e^{1/4}<2$. Thus
\[
 U_{\TT}(y)\le 2\lambda U_{\TT_i}(y)\prod_{j\ne i}g_j
 \le 2\lambda e^{(d-1)\lambda^2}U_{\TT_i}(y)\prod_{j\ne i}\sqrt{Y_j},
\]
which gives~\eqref{eq:transmit}.
\end{proof}

\subsection{Averaging over the tree}
\begin{proof}[Proof of Lemma~\ref{lem:criterion}]
Let $\TT_{\le h}$ be the tree truncated at height $h$. Put $s_h\coloneqq\EE Y_{\TT_{\le h}}^{t/2}$. By~\eqref{eq:product},
\[
 Y_{\TT}\le1-12\lambda^2+12B_d^2\prod_i Y_i.
\]
For $0\le x\le y$ and $a\ge0$, concavity gives
\[
 (a+y)^{t/2}-(a+x)^{t/2}\le y^{t/2}-x^{t/2}.
\]
Apply this with $a=1-12\lambda^2$, $x=12B_d^2$ and $y=x\prod_iY_i$ to separate the contribution of the children. We obtain
\begin{align*}
 Y_{\TT}^{t/2}-1
 &\le (1+12(B_d^2-\lambda^2))^{t/2}-1
       +(12B_d^2)^{t/2}\left(\prod_i Y_i^{t/2}-1\right)\\
 &\le 12\min\{B_d^2-\lambda^2,B_d^t\}
       +12B_d^t\left(\prod_i Y_i^{t/2}-1\right).
\end{align*}
Here $\prod_i Y_i\ge1$ and $(1+x)^{t/2}-1\le\min\{x,x^{t/2}\}$.

Given $D$, the child trees in $\TT_{\le h+1}$ are independent copies of $\TT_{\le h}$. Hence
\[
 \EE\left[\prod_{i=1}^D Y_i^{t/2}\,\middle|\,D\right]
 =\left(\EE Y_{\TT_{\le h}}^{t/2}\right)^D=s_h^D.
\]
If $s_h\le1+1/K$ then $s_h^D-1\le e^{D/K}-1\le eD/K$ since $D\le K$. Thus~\eqref{eq:criterion} gives
\[
 s_{h+1}-1\le \frac{12c_0}K+12\EE[B_D^t(s_h^D-1)]
       \le\frac{12(1+e)c_0}K\le\frac1K .
\]
As $s_0=1$, this holds for every height. By~\eqref{eq:product},
\begin{equation}\label{eq:rootmoment}
 \EE G_{\TT_{\le h+1}}(\circ,\circ)^t
 \le\EE V_{\TT_{\le h+1}}^{t/2}
 \le\lambda^{-t}\EE[B_D^t s_h^D]\le e(B_K/\lambda)^t .
\end{equation}
Using common clocks and monotone convergence, we obtain
\[
 \EE\left[\left(\EE_{\TT}\int_0^\infty\mathbf1_{\{\circ\in\xi_s\}}\,\mathrm ds\right)^t\right]
 =\lim_{h\to\infty}\EE G_{\TT_{\le h}}(\circ,\circ)^t\le e(B_K/\lambda)^t.
\]
Thus for almost every tree the mean occupation time at the root is finite. This is also the expected number of recoveries at the root, since it recovers at rate one while infected. Almost surely there are only finitely many such recoveries and each infection lasts a finite time, ruling out local survival.

Now let $t\le1$ and put $\nu_h\coloneqq\EE\sum_{y\in \TT_{\le h}}U_{\TT_{\le h}}(y)^t$. By~\eqref{eq:rootmoment}, the root contributes at most $e(B_K/\lambda)^t$ since $U_{\TT}(\circ)^2\le V_{\TT}$. Given $D$, the product over siblings in~\eqref{eq:transmit} is independent of the subtree at child $i$. Thus for the child trees of $\TT_{\le h+1}$,
\[
 \EE\left[\sum_{i=1}^D
 \left(\sum_{y\in\TT_i}U_{\TT_i}(y)^t\right)
 \prod_{j\ne i}Y_j^{t/2}\,\middle|\,D\right]
 =D\nu_h s_h^{D-1}.
\]
It follows that
\[
 \nu_{h+1}\le e(B_K/\lambda)^t+2^t\EE[D B_D^t s_h^{D-1}]\nu_h
 \le e(B_K/\lambda)^t+2e c_0 \nu_h .
\]
In particular $\sup_h \nu_h<\infty$. If $\sigma_h$ is the extinction time on $\TT_{\le h}$, the expected total occupation time bounds the mean of this extinction time, so
\[
 \big(\EE_{\TT_{\le h}}\sigma_h\big)^t
 \le \left(\sum_{y\in \TT_{\le h}}G_{\TT_{\le h}}(\circ,y)\right)^t
 \le \sum_{y\in \TT_{\le h}} U_{\TT_{\le h}}(y)^t .
\]
Using common clocks, $\sigma_h\uparrow\sigma$ almost surely since bounded offspring ensures nonexplosion. Monotone convergence first over clocks and then over trees completes the proof.
\end{proof}

For the lower bound in Theorem~\ref{thm:main} we take $t$ of order $1/\log K$ in Lemma~\ref{lem:criterion}.

\begin{lemma}\label{lem:extinction}
Fix $\delta>0$ and $M\ge1$. There is an $a=a(\delta,M)>0$ such that for every sufficiently large $K$ and every offspring count $D$ with $0\le D\le K$ and $\EE D^{1+\delta}\le M$, the contact process on the Galton--Watson tree dies out almost surely at rate
\[
    \lambda=a\,\frac{\log K}{\sqrt K}.
\]
\end{lemma}
\begin{proof}
Choose $A$ so large that $2Me^{-A/2}<c_0$, and $a\in(0,1)$ so small that $3Aa^2\le\delta$. Take $t\coloneqq A/\log K$. For $1\le d\le K$, concavity gives $\log d\ge (d-1)\log K/(K-1)$, so
\[
 3t\lambda^2(d-1)=3Aa^2\frac{d-1}{K}\log K\le\delta\log d.
\]
Hence
\[
 B_d^t\le\lambda^t e^{3t\lambda^2d/2}
 \le\lambda^t e^{3t\lambda^2/2}d^{\delta/2}
 \le 2\lambda^t d^{\delta/2}.
\]
Since $t\log\lambda=-A/2+A\log(a\log K)/\log K\to-A/2$, we obtain $\EE[D B_D^t]\le 2M\lambda^t<c_0$.

For the second condition in~\eqref{eq:criterion}, if $d\le K/\log^2 K$ then $d\lambda^2\le a^2\le1$. Using $1-e^{-x}\le x$ gives
\[
 B_d^2-\lambda^2
 =\lambda^2 e^{2d\lambda^2}(d\lambda^2+1-e^{-2d\lambda^2})
 \le 3d\lambda^4 e^{2d\lambda^2}\le 3e^2d\lambda^4.
\]
For $d>K/\log^2 K$ we instead use
\[
 B_d^t\le 2d^{\delta/2}
 =2d^{1+\delta}d^{-1-\delta/2}
 \le 2d^{1+\delta}(K/\log^2 K)^{-1-\delta/2}.
\]
Hence
\begin{align*}
 K\EE\min\{B_D^2-\lambda^2,B_D^t\}
 &\le 3e^2K\lambda^4\EE D+2KM(K/\log^2 K)^{-1-\delta/2}\\
 &=O\left(\frac{\log^4 K}{K}+\frac{(\log K)^{2+\delta}}{K^{\delta/2}}\right)
 =o(1).
\end{align*}
Lemma~\ref{lem:criterion} now applies.
\end{proof}

\section{Returns in a finite chain of stars}\label{sec:chain}
For a sequence of $L$ stars of size $m$, Can~\cite[Proposition~3.2]{Can} uses the transmission estimates of Mountford, Valesin and Yao~\cite[Lemmas~3.1--3.2]{MVY} to show that, under a spacing condition, the process from full occupancy survives until time $\exp(c\lambda^2 Lm)$ with high probability as $L\to\infty$. Nguyen and Sly~\cite[Propositions~4.1--4.2]{NS} find chains of stars in finite random graphs and obtain the analogous lower bound $1.01^L$ on the survival time. Bartha, Komj\'athy and Valesin~\cite[Section~6.2]{BKV} use an infinite path of stars to prove local survival for degree-penalised contact processes on Galton--Watson trees.

In Lemma~\ref{lem:returns} only the centre of the middle star is initially infected. To obtain a return there we adapt the percolation comparison and Peierls argument of Nguyen and Sly~\cite[Lemmas~4.4--4.5]{NS} to paths with prescribed endpoints in a strip.

In the oriented lattice with vertices $(i,j)$, $j\ge0$, $i+j$ even, the bonds go from $(i,j)$ to $(i\pm1,j+1)$. We restrict to the strip $|i|\le r$, for an integer $r\ge 3$.

To specify which bonds may depend on one another, fix a collection of unordered pairs of distinct bonds. Two bonds \emph{conflict} if they form one of these pairs.

\begin{lemma}\label{lem:dual}
Suppose each bond conflicts with at most $D_0$ others and any $j$ pairwise nonconflicting bonds are all closed with probability at most $q^j$. Set $\theta\coloneqq 4q^{1/(2(D_0+1))}$. For any integer $h\ge1$ the probability of no open directed path from $(0,0)$ to $(0,2h)$ is at most
\begin{equation}\label{eq:dual}
      \sum_{L\ge1}2L\theta^L+2h\sum_{L\ge r}\theta^L .
\end{equation}
\end{lemma}
\begin{proof}
In coordinates $(x,y)\coloneqq ((j+i)/2,(j-i)/2)$ the paths go east and north from $(0,0)$ to $(h,h)$ inside $[0,h]^2$. Since $i=x-y$, the strip becomes $|x-y|\le r$ (Figure~\ref{fig:strip}, left). The upper boundary goes north whenever the strip and square permit, and east otherwise. The lower boundary is its reflection across $x=y$. Unit squares tile the region between them.

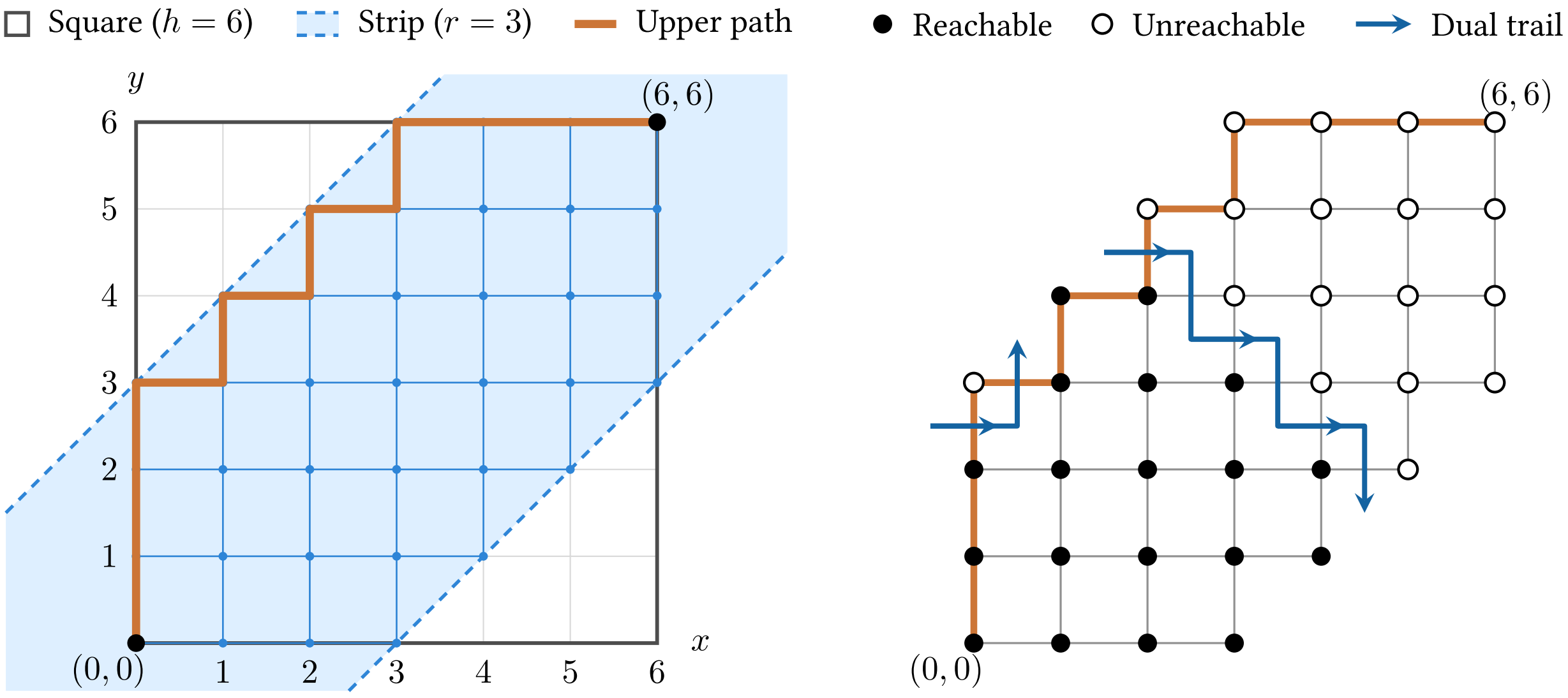
\begin{figure}[htbp]
\centering
\definecolor{stripfill}{RGB}{222,239,255}
\definecolor{lattice}{RGB}{46,133,215}
\definecolor{dual}{RGB}{20,99,161}
\definecolor{upperpath}{RGB}{204,117,54}
\newcommand{\upperboundary}{(0,0) -- (0,3) -- (1,3) -- (1,4) -- (2,4)
    -- (2,5) -- (3,5) -- (3,6) -- (6,6)}
\begin{tikzpicture}[x=.9cm,y=.9cm,font=\small,
    strip edge/.style={lattice,dash pattern=on 3pt off 2.4pt,line width=1pt},
    upper/.style={upperpath,line width=2.4pt,line join=round}]
  \draw[black!70,line width=1pt] (-1.5,7) rectangle ++(.26,.26);
  \node[right] at (-1.16,7.13) {Square ($h=6$)};
  \fill[stripfill] (1.85,7) rectangle ++(.48,.26);
  \draw[strip edge] (1.85,7) -- ++(.48,0) (1.85,7.26) -- ++(.48,0);
  \node[right] at (2.41,7.13) {Strip ($r=3$)};
  \draw[upper] (5.05,7.13) -- ++(.48,0);
  \node[right] at (5.61,7.13) {Upper path};
  \fill[stripfill] (-1.5,-.55) -- (2.45,-.55) -- (7.5,4.5)
    -- (7.5,6.55) -- (3.55,6.55) -- (-1.5,1.5) -- cycle;
  \draw[strip edge] (-1.5,1.5) -- (3.55,6.55) (2.45,-.55) -- (7.5,4.5);
  \draw[black!15] (0,0) grid[step=.9cm] (6,6);
  \draw[black!70,line width=1.1pt] (0,0) rectangle (6,6);
  \foreach \k in {0,...,6} {
    \pgfmathtruncatemacro{\lo}{max(0,\k-3)}
    \pgfmathtruncatemacro{\hi}{min(6,\k+3)}
    \draw[lattice,line width=.5pt] (\lo,\k) -- (\hi,\k) (\k,\lo) -- (\k,\hi);
    \foreach \j in {\lo,...,\hi} \fill[lattice] (\j,\k) circle[radius=1.3pt];
  }
  \draw[upper] \upperboundary;
  \foreach \k in {0,6} \fill (\k,\k) circle[radius=2.6pt];
  \foreach \k in {1,...,6} {
    \node[below] at (\k,-.06) {$\k$};
    \node[left] at (-.06,\k) {$\k$};
  }
  \node at (-.32,-.32) {$(0,0)$};
  \node at (6.24,6.3) {$(6,6)$};
  \node at (6.5,0) {$x$};
  \node at (0,6.45) {$y$};
\end{tikzpicture}\hfill
\begin{tikzpicture}[x=.9cm,y=.9cm,font=\small,
    trail/.style={draw=dual,line width=1.5pt,line join=round,>=stealth},
    vertex/.style={draw=black,line width=.8pt,radius=2.8pt}]
  \fill (-1.05,7.13) circle[radius=2.8pt];
  \node[right] at (-.85,7.13) {Reachable};
  \draw[vertex,fill=white] (1.48,7.13) circle;
  \node[right] at (1.68,7.13) {Unreachable};
  \draw[trail,->] (4.4,7.13) -- ++(.64,0);
  \node[right] at (5.12,7.13) {Dual trail};
  \foreach \k in {0,...,6} {
    \pgfmathtruncatemacro{\lo}{max(0,\k-3)}
    \pgfmathtruncatemacro{\hi}{min(6,\k+3)}
    \draw[black!43,line width=.6pt] (\lo,\k) -- (\hi,\k) (\k,\lo) -- (\k,\hi);
  }
  \draw[upperpath,line width=2pt,line join=round] \upperboundary;
  \foreach \x in {0,...,6} {
    \pgfmathtruncatemacro{\lo}{max(0,\x-3)}
    \pgfmathtruncatemacro{\hi}{min(6,\x+3)}
    \foreach \y in {\lo,...,\hi} {
      \pgfmathtruncatemacro{\reachable}{(\x+\y<=6) && !(\x==0 && \y==3)}
      \ifnum\reachable=1
        \fill (\x,\y) circle[radius=2.8pt];
      \else
        \draw[vertex,fill=white] (\x,\y) circle;
      \fi
    }
  }
  \draw[trail,->] (-.5,2.5) -| (.5,3.5);
  \draw[trail,->] (1.5,4.5) -| (2.5,3.5) -| (3.5,2.5) -| (4.5,1.5);
  \foreach \x/\y in {-.5/2.5,1.5/4.5,2.5/3.5,3.5/2.5}
    \draw[trail,->] (\x,\y) -- ++(.78,0);
  \node at (-.32,-.32) {$(0,0)$};
  \node at (6.24,6.3) {$(6,6)$};
  \path (-1.5,-.55) rectangle (7.5,6.55);
\end{tikzpicture}
\caption{The upper boundary for $h=6$ and $r=3$ (left). In the example on the right, this boundary has two entrances and one exit.}
\label{fig:strip}
\end{figure}

Suppose no open directed path leads from $(0,0)$ to $(h,h)$. Colour the vertices reachable from $(0,0)$ by open directed paths black and the rest white. To trace the interface between the colours, draw a perpendicular unit dual edge through the midpoint of each bond joining unlike colours, directed with the black vertex on its right. At a boundary bond the dual edge extends half a step outside the region.

The shorter trail in Figure~\ref{fig:strip} returns to the upper boundary. To see why the trails cannot all return, walk along that boundary from $(0,0)$ to $(h,h)$. Each change from black to white gives a dual edge entering the region and each change back gives one leaving it. Since the walk starts at a black vertex and ends at a white one, there is one more entrance than exit.

Now trace a trail from each upper entrance in turn, following the directed dual edges until the first exit and never using an edge twice. We can always continue at the centre of a square because the colour changes around it alternate, giving as many incoming edges as outgoing ones. Since there are only finitely many edges, the trails must all exit through distinct bonds. At least one must therefore reach the lower boundary.

Let $L$ be the length of such a trail. Each east or south step increases $x-y$ by one and every other step decreases it by one. Since the trail starts at $x-y\le-1$ and ends at $x-y\ge1$, at least half of its $L$ steps go east or south. Each east step crosses a north bond from black to white, and each south step crosses an east bond from black to white. These bonds must all be closed. For a prescribed trail, repeatedly select one of these bonds and remove it together with all remaining bonds that conflict with it. Each step removes at most $D_0+1$ bonds, so we select at least $L/[2(D_0+1)]$ pairwise nonconflicting bonds. The probability that all these bonds are closed is at most $q^{L/[2(D_0+1)]}$ by hypothesis.

To count the possible trails, fix an upper boundary bond $e$ and let $A_{e,L}$ be the event that a directed dual trail of length $L$ enters through $e$ and exits through the lower boundary. For fixed $e$ and $L$ there are at most $4^L$ possible step sequences, so a union bound gives
\[
   \PP(A_{e,L})\le 4^L q^{L/[2(D_0+1)]}=\theta^L.
\]

For $L<r$ the initial point must have $-L\le x-y\le-1$. This rules out the staircase along the strip boundary when $h>r$, since all its external dual endpoints have $x-y=-r$. Each of the $L$ possible values of $x-y$ occurs at most once on the left side and once on the top side, giving at most $2L$ choices of $e$. For $L\ge r$ we count all $2h$ upper boundary bonds.

If there is no open directed path to $(h,h)$, at least one of the events $A_{e,L}$ occurs. A union bound over lengths and starting bonds gives
\[
   \PP(\text{no open directed path to }(h,h))
   \le \sum_{L\ge1}\sum_e\PP(A_{e,L})
   \le \sum_{1\le L<r}2L\theta^L+2h\sum_{L\ge r}\theta^L.
\]
Extending the sum over $1\le L<r$ to all $L\ge1$ gives~\eqref{eq:dual}.
\end{proof}

For each integer $r\ge0$ let $F_r$ consist of a path of centres indexed by $-r,\ldots,r$ with $n$ private leaves at each centre. Write $v$ for the middle centre.

\begin{lemma}\label{lem:returns}
Suppose $u\coloneqq n\lambda^2\to\infty$ and $\lambda u^{1/3}\to0$. There are absolute constants $c,c_1>0$ such that, starting with only $v$ infected, for all sufficiently large $n$ we have
\begin{equation}\label{eq:star}
 \PP_{F_0}(v\in\xi_t)\ge c_1\qquad
 (2\le t\le\exp(u-3u^{2/3})).
\end{equation}
Suppose also that $s\coloneqq u+\log\lambda$ satisfies $s/u^{2/3}\to\infty$. Put $W\coloneqq\lambda^{-1}e^{s/2}$. For all integers $r\ge3$ and $0\le h\le e^{csr}$,
\begin{equation}\label{eq:chain}
 \PP_{F_r}(v\in\xi_{2+2hW})\ge c_1 .
\end{equation}
\end{lemma}
\begin{proof}
Starting with many infected leaves, Huang and Durrett~\cite[Theorem~1.5]{HDperiodic} obtained the leading constant one in the exponent for survival on a star. In~\eqref{eq:star} we need an explicit error in the exponent and a return to the centre at a prescribed time. At time $t$ let $i_t$ be the indicator that the centre is infected and $k_t$ the number of infected leaves. Call the star \emph{lit} if $k_t\ge n\lambda/4$. Starting lit, let $\sigma$ be the first time $t$ with $k_t\le\eta n\lambda$, where $\eta\coloneqq u^{-1/3}$. We claim that for some absolute constant $c_2>0$, uniformly for $T\ge u$,
\begin{align}
 \PP(\sigma\le T)&\le e^{-c_2u}+o(1)\,T e^{-u+3u^{2/3}},\label{eq:loss}\\
 \PP(\sigma>T,\ k_T<n\lambda/4)&\le e^{-c_2u}.\label{eq:lit}
\end{align}
As in the proof of Pemantle's Theorem~4.1~\cite[pp.~2107--2108]{Pemantle}, we use an exponential weight in $k$ with a factor depending on the state of the centre. Set $b\coloneqq1-\eta$, $f(i,k)\coloneqq(2/\eta)^{1-i}e^{-b\lambda k}$ and $f_t\coloneqq f(i_t,k_t)$. For the generator $\mathcal L$,
\[
 \frac{\mathcal L f}{f}=
 \begin{cases}
 2/\eta-1+\lambda(n-k)(e^{-b\lambda}-1)+k(e^{b\lambda}-1), &i=1,\\
 k(e^{b\lambda}-1-(1-\eta/2)\lambda), &i=0.
 \end{cases}
\]
Since $\lambda=o(\eta)$,
\[
 e^{b\lambda}-1-(1-\eta/2)\lambda
 =-\eta\lambda/2+O(\lambda^2)\le-\eta\lambda/3.
\]
Thus for $i=0$ before $\sigma$ we have $\mathcal L f/f\le-\eta\lambda k/3\le-\eta^2u/3$. For $i=1$ and $k\le(1-\eta)n\lambda$, Taylor expansion gives
\begin{align*}
 \lambda(n-k)(e^{-b\lambda}-1)+k(e^{b\lambda}-1)
 &=-bu+b\lambda k+O(\lambda u)\\
 &\le-b\eta u+O(\lambda u).
\end{align*}
Hence $\mathcal L f/f\le 2/\eta-1-b\eta u+O(\lambda u)<-1$ since $2/\eta+\lambda u=o(\eta u)$. When $i=1$ and $k$ is larger, $(\mathcal L+1)f$ is bounded by $(2/\eta+2\lambda k)e^{-b\lambda k}$, decreasing on this range. Thus for some absolute constant $C>0$, before $\sigma$ we have
\[
 \mathcal L f\le -f+C u e^{-b(1-\eta)u}\eqqcolon -f+R .
\]
Since $f_\sigma\ge e^{-b\eta u}$, applying Dynkin's formula to $f_t$ and $e^t f_t$ up to $T\wedge\sigma$ gives
\begin{align*}
 e^{-b\eta u}\PP(\sigma\le T)
 &\le \EE f_{T\wedge\sigma}\le f_0+TR,\\
 e^T\EE[f_T\mathbf1_{\{\sigma>T\}}]
 &\le \EE\big[e^{T\wedge\sigma}f_{T\wedge\sigma}\big]
 \le f_0+R(e^T-1).
\end{align*}
The star starts lit, so $f_0\le (2/\eta)e^{-bu/4}$. Multiplying the first bound by $e^{b\eta u}$ gives~\eqref{eq:loss} since
\begin{align*}
 e^{b\eta u}f_0&\le (2/\eta)e^{-b(1/4-\eta)u}
 =e^{-(1/4+o(1))u},\\
 e^{b\eta u}R&=Cu e^{-b(1-2\eta)u}
 =Cu e^{-2u^{1/3}}e^{-u+3u^{2/3}}
 =o\big(e^{-u+3u^{2/3}}\big).
\end{align*}
On $\{k_T<n\lambda/4\}$ we have $f_T\ge e^{-bu/4}$, so the second bound gives
\[
 \PP(\sigma>T,\ k_T<n\lambda/4)
 \le (2/\eta)e^{-T}+e^{bu/4}R
 = (2/\eta)e^{-T}+Cu e^{-b(3/4-\eta)u}.
\]
This proves~\eqref{eq:lit} since $T\ge u$.

\paragraph{Starting and returning at the centre.}
Suppose the centre starts infected and does not recover in the first unit. For a leaf that starts healthy, look backwards from time one until the first incoming arrow or recovery at the leaf. It is infected at time one if we see an arrow first, before reaching time zero. This has probability
\[
 \int_0^1\lambda e^{-(1+\lambda)t}\,\mathrm dt
 =\frac{\lambda}{1+\lambda}(1-e^{-(1+\lambda)})\ge\lambda/2
\]
for small $\lambda$. The leaves are conditionally independent, so by Chebyshev's inequality the conditional probability that the star is unlit at time one is at most
\[
 \PP\big(\operatorname{Bin}(n,\lambda/2)<n\lambda/4\big)
 \le\frac{n\lambda/2}{(n\lambda/4)^2}=\frac8{n\lambda}=o(1).
\]
Since the centre avoids recovery with probability $e^{-1}$, the star is lit at time one with probability at least $c_3\coloneqq e^{-1}/2$.

Conversely, suppose $k>\eta n\lambda$ leaves are infected. The same integral gives the probability that a given infected leaf sends an arrow to the centre within one unit before recovering. Requiring also no recovery at the centre, we get
\[
 \PP(i_1=1)\ge e^{-1}\big(1-(1-\lambda/2)^k\big)
 \ge e^{-1}\big(1-e^{-u^{2/3}/2}\big)\ge c_3,
\]
since $\lambda k>\eta u=u^{2/3}$.

For $t$ as in~\eqref{eq:star}, suppose the star is lit at time one. By~\eqref{eq:loss} with $T=\exp(u-3u^{2/3})$, the probability of dropping to $\eta n\lambda$ infected leaves by time $t-1$ is $o(1)$. Applying the return estimate in $[t-1,t]$ gives $\PP_{F_0}(v\in\xi_t)\ge c_3(1-o(1))c_3$, proving~\eqref{eq:star}.

\paragraph{Infecting a neighbour.}
For large $u$ we have $s\le u$, so $\log W=u-s/2\ge u/2$ and hence $W/2\ge u$. Starting lit, for any fixed $T\in[W/2,W]$ we obtain from~\eqref{eq:loss} and~\eqref{eq:lit}
\begin{align*}
 \PP(\sigma\le W\text{ or }k_T<n\lambda/4)
 &\le \PP(\sigma\le W)+\PP(\sigma>T,\ k_T<n\lambda/4)\\
 &\le 2e^{-c_2u}+o(1)\,W e^{-u+3u^{2/3}}\\
 &\le 2e^{-c_2s}+e^{-s/2+3u^{2/3}}\le e^{-c_4s},
\end{align*}
where we may take any fixed $0<c_4<\min\{c_2,1/2\}$ since $u^{2/3}=o(s)$.

Start with a lit source and an empty neighbouring star, the target. Ignore arrows from the target back to the source, so the source evolves as an isolated star. During $[0,W/2]$ we have $\lfloor W/6\rfloor$ successive trials of length three. A trial succeeds if the target is lit at its end.

Given the history at the start of a trial, suppose the source has more than $\eta n\lambda$ infected leaves. Its centre is infected at the end of the first unit with probability at least $c_3$. In the second unit require no recovery at either centre and an arrow from the source centre to the target centre. Starting with the target centre infected, the target is lit at the end of the third unit with probability at least $c_3$. Since $1-e^{-\lambda}\ge\lambda/2$ for small $\lambda$, the conditional probability of success is at least
\[
 c_3\,e^{-2}(1-e^{-\lambda})\,c_3\ge c_5\lambda,
 \qquad c_5\coloneqq c_3^2 e^{-2}/2.
\]

Let $A_j$ be the event that the first $j$ trials fail and $\sigma>3j$. On $A_j$ the source has enough infected leaves at time $3j$ for the next trial. Conditioning on the history up to $3j$ gives
\[
 \PP(A_{j+1})\le\PP(A_j,\ \text{trial }j+1\text{ fails})
 \le (1-c_5\lambda)\PP(A_j).
\]
Iterating from $\PP(A_0)=1$, we obtain
\[
 \PP(A_{\lfloor W/6\rfloor})
 \le (1-c_5\lambda)^{\lfloor W/6\rfloor}
 \le \exp\big(-c_5\lambda\lfloor W/6\rfloor\big)
 \le e^{-c_4s},
\]
since $c_5\lambda\lfloor W/6\rfloor\sim c_5e^{s/2}/6$ grows faster than $c_4s$. If no trial succeeds, either $\sigma\le W$ or $A_{\lfloor W/6\rfloor}$ occurs.

If the first successful trial ends at time $t$, condition on the history up to $t$. The target is now lit and $W-t\in[W/2,W]$. Even ignoring all further arrows from the source, the estimate for a lit star with $T=W-t$ gives probability at most $e^{-c_4s}$ that the target is unlit at $W$. Thus
\begin{align*}
 \PP(\text{target unlit at }W)
 &\le \PP(\sigma\le W)+\PP(A_{\lfloor W/6\rfloor})+e^{-c_4s}\\
 &\le 3e^{-c_4s}\le e^{-c_6s}\eqqcolon q,
\end{align*}
where $c_6\coloneqq c_4/2$ since $\log 3\le c_4s/2$ for large $s$.

\paragraph{Returning to the middle.}
Condition on the middle star being lit at time one. Use the strip of Lemma~\ref{lem:dual} with time layers at $1+jW$. From a lit source, test each bond by running only the two stars over this step, starting with the actual source configuration and an empty target. Open the bond if the target ends lit. Declare bonds from unlit sources open. By attractiveness every star reached by an open path from the initial site is lit at the corresponding time.

Two bonds conflict if they are in the same layer and share a star. In each layer the sources and targets have opposite parity. Each bond therefore conflicts with at most one other bond leaving its source and one other bond entering its target, so we may take $D_0=2$. Given the past, disjoint pairs of stars use independent clocks. Conditioning successively over layers shows that any $j$ pairwise nonconflicting bonds are all closed with probability at most $q^j$. Take $c\coloneqq c_6/24$, so that for large $s$,
\[
 \theta=4q^{1/6}=4e^{-c_6s/6}=4e^{-4cs}\le e^{-2cs}\le1/2.
\]
For $1\le h\le e^{csr}$, Lemma~\ref{lem:dual} bounds the probability of no open path back to the middle by
\[
 \frac{2\theta}{(1-\theta)^2}+\frac{2h\theta^r}{1-\theta}
 \le 8e^{-2cs}+4e^{csr}e^{-2csr}=o(1)
\]
uniformly in $r$ and $h$. For $h=0$ no bonds are needed. Allowing one unit to light the middle star initially and one unit for the final return to its centre gives
\[
 \PP_{F_r}(v\in\xi_{2+2hW})\ge c_3(1-o(1))c_3\ge c_3^2/2.
\]
Thus $c_1\coloneqq c_3^2/2$ works in both~\eqref{eq:star} and~\eqref{eq:chain}.
\end{proof}

\section{Connecting the finite chains}\label{sec:join}
For $\EE D>1$, write $\lambda_1,\lambda_2$ for the almost sure critical values on the event that $\TT$ is infinite~\cite[p.~3900]{NNS}. In the proofs, $\PP$ and $\EE$ average over the tree and the clocks without conditioning on the tree being infinite. Thus, given the tree up to any generation, the descendant trees rooted at that generation are independent copies~of~$\TT$.

We adapt the return argument of Pemantle~\cite[pp.~2098--2099, 2109--2110]{Pemantle}. We will choose a time $U>0$ and a collection of descendants $w$ of the root, all at the same depth. For an integer $i\ge0$, we seek a return at time $2(i+1)U$ along a path of the form
\[
   (\circ,0)\leadsto(w,U)\leadsto(w,(2i+1)U)
              \leadsto(\circ,2(i+1)U).
\]
We look for the middle connection first. The disjoint trees rooted at these descendants give us independent chances of finding a return at some $w$ after $2iU$ units of time. Once we have found one, we need only reach that particular $w$ and come back. We therefore want many such descendants and a uniform lower bound on the probability of reaching each one individually at the same time $U$.

For trees without leaves, Huang~\cite[Theorem~1.3]{Huang} proves exponential growth on survival. We use a finite-tree estimate of Nam, Nguyen and Sly~\cite{NNS} to choose targets from the tree alone, one block of $N$ generations at a time. Write $|y|$ for the depth of a vertex $y$ and $\TT_{\le N}$ for the tree truncated at depth $N$.

\begin{lemma}\label{lem:block}
Suppose $D$ is bounded, $\EE D>1$ and $\lambda>\lambda_1$. There exist an integer $N\ge1$, a time $t>0$ and a probability $p\in(0,1)$ such that
\[
  \kappa\coloneqq \EE\#\{y: |y|=N,\ \PP_{\TT_{\le N}}(y\in\xi_t)\ge p\}
     >\frac{1}{\sqrt p}.
\]
The vertices counted here are our targets. Their selection uses only offspring counts at depths less than $N$.
\end{lemma}
\begin{proof}
For $L\ge1$ and $t_0>0$, let $Z_k$ count the vertices at depth $kL$ infected at time $kt_0$ in the process on $\TT_{\le kL}$ started from the root alone. By~\cite[Lemma~7.6]{NNS}, applied with offspring distribution $D$, we can choose $L,t_0$ so that $\EE Z_1>1$.

We only need the expectation bound from the iteration in the proof of~\cite[Lemma~7.5]{NNS}. On $\TT_{\le (k+1)L}$, restrict the process to $\TT_{\le kL}$ until time $kt_0$. For the next $t_0$ units of time, run it only in the disjoint descendant trees rooted at the $Z_k$ infected vertices at depth $kL$. Conditional on the first stage, these trees are independent copies of $\TT_{\le L}$ with fresh clocks. Since the restrictions only remove infection paths,
\[
   \EE Z_{k+1}\ge(\EE Z_1)(\EE Z_k),\qquad\text{so}\qquad
   \EE Z_k\ge(\EE Z_1)^k.
\]
Choose $k$ with $\EE Z_k>2$ and set $N\coloneqq kL$ and $t\coloneqq kt_0$. If no $p\in(0,1)$ satisfied the claimed inequality, then
\begin{align*}
   2<\EE Z_k
   =&\EE\sum_{|y|=N}\PP_{\TT_{\le N}}(y\in\xi_t)\\
   =&\int_0^1\EE\#\left\{y: |y|=N,\ \PP_{\TT_{\le N}}(y\in\xi_t)\ge p\right\}\,\mathrm dp
   \le\int_0^1\frac{\mathrm dp}{\sqrt p}=2,
\end{align*}
a contradiction.
\end{proof}

\paragraph{Centres of chains.}
For each integer $d\ge1$ put $q_d\coloneqq\PP(D\ge d)$. Fix integers $n,m\ge1$ and $d\ge n+2m+1$. Call a vertex with at least $d$ children a \emph{hub}. Reserve $n$ of its children as private leaves, two groups of $m$ children to continue the chain and one more child from which to search for other chains. Use fixed positions for all these choices.

For an integer $r\ge3$, call a vertex \emph{selected} if it is a hub and we can follow two arms of $r$ further hubs below it, starting through different groups and continuing through the first group at each step. To bound the probability of selection from below, try the first available hub at each step and stop if there is none.

For $0<q_d<1$ put $C\coloneqq-\log(1-(1-q_d)^m)$. Each of the $2r$ steps examines a fresh group of $m$ children, so this greedy choice gives
\begin{equation}\label{eq:sel}
 \PP(\circ\text{ selected})\ge q_d\big[1-(1-q_d)^m\big]^{2r}=q_d e^{-2Cr}.
\end{equation}
A selected vertex is the centre of a copy of $F_r$. Since selection does not use the subtree at the search child, this subtree still has the law of $\TT$.

In each block we choose targets at depth $N$ using only the offspring counts at smaller depths. As in Lemma~\ref{lem:block}, write $\kappa$ for the expected number of targets and $p$ for a lower bound on each target's infection probability at time $t$ on the block. When $\lambda>\lambda_1$ the lemma gives $\log(1/p)/\log\kappa<2$. At any rate $\lambda>0$ we can also take all children as targets with
\begin{equation}\label{eq:one}
 N=t=1,\qquad \kappa=\EE D,\qquad p=e^{-2}(1-e^{-\lambda}).
\end{equation}
Indeed an arrow to a given child and no recovery at either endpoint during the unit suffice.

\begin{proposition}\label{prop:local}
Suppose $0<q_d<1$ and $\EE D>1$. Let $c,c_1$ be as in Lemma~\ref{lem:returns}. Suppose that at some rate $0<\rho\le\min\{\lambda,1/4\}$ with $s=n\rho^2+\log\rho>0$, the chain estimate~\eqref{eq:chain} holds for every integer $r\ge3$. If the targets at rate $\lambda$ have $1<\kappa<\infty$ and satisfy
\begin{equation}\label{eq:cost}
  3C\,\frac{\log(1/p)}{\log\kappa}<cs,
\end{equation}
then local survival has positive probability at rate $\lambda$.
\end{proposition}
\begin{proof}
We first count the selected vertices that can serve as final targets. Condition on a selected root. Starting at the child reserved for the search, apply the rule to its block, then to the block of each target, and so on for
\[
 j\coloneqq\left\lceil\frac{3Cr}{\log\kappa}\right\rceil
\]
steps. Each new block has the original law, so we expect $\kappa^j$ final targets. These are all at depth $1+jN$ and their descendant trees are still independent copies of $\TT$. Thus by~\eqref{eq:sel} the number $R$ of selected final targets satisfies
\[
 \EE[R\mid\circ\text{ selected}]=\kappa^j\PP(\circ\text{ selected})
 \ge q_d e^{Cr}\longrightarrow\infty
\]
as $r\to\infty$ with all other parameters fixed.

\paragraph{Transmission at a common time.}
Fix the tree and one of these $R$ vertices $w$. Allow one unit for the edge to the search child and $t$ for each of the $j$ blocks leading to $w$. The events for successive steps use disjoint time intervals. Thus we can reach $w$ at time $L\coloneqq1+jt$ with probability at least $p_0p^j$, where $p_0\coloneqq e^{-2}(1-e^{-\lambda})$.

Recall that $W=\rho^{-1}e^{s/2}$ and put $H\coloneqq\lfloor e^{csr}\rfloor$. For $0\le h\le H$ consider the interval
\[
    [2+2hW,\,2+2hW+L].
\]
Trial $h$ succeeds if there is a path following the prescribed steps from the root at the start of this interval to $w$ at its end. We do not yet require the root to be infected at the start. Put $U\coloneqq4+2HW+L$. The time remaining after the trial is
\[
 U-(2+2hW+L)=2+2(H-h)W,
\]
so we can apply~\eqref{eq:chain} backwards from $w$ as well as forwards from the root.

Use only multiples $h$ of $\lceil L\rceil$, so successive trials start more than $L$ time units apart. These $1+\lfloor H/\lceil L\rceil\rfloor$ trials use disjoint time intervals and have the same success probability. The number $J$ of successes is therefore binomial. Since $j\le1+3Cr/\log\kappa$ and $p<1$,
\[
 p^j\ge p^{1+3Cr/\log\kappa}
 =p\exp\!\left(-3Cr\frac{\log(1/p)}{\log\kappa}\right).
\]
Using $H\ge e^{csr}/2$ for large $r$, we get
\begin{align*}
 \EE_{\TT} J
 &\ge \left(1+\left\lfloor\frac{H}{\lceil L\rceil}\right\rfloor\right)p_0p^j
 \ge\frac{H p_0p^j}{\lceil L\rceil}\\
 &\ge\frac{p_0p}{2\lceil L\rceil}
 \exp\!\left[r\left(cs-3C\frac{\log(1/p)}{\log\kappa}\right)\right]
 \longrightarrow\infty
\end{align*}
by~\eqref{eq:cost} and $L=O(r)$.

To complete a crossing we need paths on either side of a successful trial. Write $A\coloneqq\{(\circ,0)\leadsto(w,U)\}$. For a fixed $h$, condition only on the success of trial $h$. Run the process forwards from $(\circ,0)$ in the chain at $\circ$ up to the start of the trial and backwards from $(w,U)$ in the chain at $w$ to its end. These exterior intervals still have independent fresh clocks. By~\eqref{eq:chain}, each centre is occupied at the required time with probability at least $c_1$, since we can thin the arrows to rate $\rho$ on the chains. Thus
\[
 \PP_{\TT}(A\mid\text{trial }h\text{ succeeds})\ge c_1^2.
\]

Completing different crossings may use the same clocks in the chains. We only need the conditional bound for one $h$ at a time. Summing and applying Cauchy--Schwarz gives
\[
 c_1^2\EE_{\TT} J\le \EE_{\TT}[J\mathbf1_A]\le\sqrt{\EE_{\TT}[J^2]\PP_{\TT}(A)}.
\]
Since $\EE_{\TT} J^2\le(\EE_{\TT} J)^2+\EE_{\TT} J$, for large $r$ we have
\[
 \PP_{\TT}(A)\ge c_1^4\frac{\EE_{\TT} J}{1+\EE_{\TT} J}\ge c_1^4/2\eqqcolon p_* .
\]
The bound also holds in reverse. Fix $r$ so large that it holds for all $w$ and $p_*^2\EE[R\mid\circ\text{ selected}]>1$.

\paragraph{Returns to the root.}
For $i\ge0$ put $a_i\coloneqq\PP(\circ\in\xi_{2iU}\mid\circ\text{ selected})$. Given root selection, reveal the search blocks and then only which final targets are selected. The $R$ trees rooted at selected targets remain independent, each with the law of $\TT$ conditioned on a selected root.

For each such $w$ look for a path from $(w,U)$ to $(w,(2i+1)U)$ within its descendant tree. The probability of at least one such path is $1-(1-a_i)^R$. If there is one, choose the first such $w$. Given the full tree and the clocks in the middle interval, both exterior crossings still succeed with probability at least $p_*^2$. Joining the three paths and averaging gives
\[
 a_{i+1}\ge F(a_i),\qquad
 F(x)\coloneqq p_*^2\EE[1-(1-x)^R\mid\circ\text{ selected}].
\]
We have $F(0)=0$ and $F'(0)=p_*^2\EE[R\mid\circ\text{ selected}]>1$. Thus there is an $x_0\in(0,1)$ with $F(x_0)\ge x_0$. Since $F$ is increasing and $a_0=1$, we have $a_i\ge x_0$ for every $i$. It follows that
\[
 \PP(\circ\in\xi_{2iU}\text{ for infinitely many }i)
 \ge \limsup_{i\to\infty}\PP(\circ\in\xi_{2iU})
 \ge x_0\PP(\circ\text{ selected})>0.\qedhere
\]
\end{proof}

\begin{proof}[Proof of Theorem~\ref{thm:main}]
Since the process dies out on every finite tree and $\lambda_2(\TT)$ is almost surely constant on infinite trees, positive probability of local survival at rate $\lambda$ implies $\lambda_2\le\lambda$. Use Proposition~\ref{prop:local} with $d=\lceil K/2\rceil$, $m=1$ and $n=d-3$. We have $0<q_d<1$ for large $K$ by the tail and moment assumptions, and $C=-\log q_d\le\alpha\log K$.

First take $\rho=a\log K/\sqrt K$ from Lemma~\ref{lem:extinction}. Then $u=n\rho^2\sim(a^2/2)\log^2 K$, $s\sim u$ and $\rho u^{1/3}\to0$. Thus Lemma~\ref{lem:returns} applies. For every $\lambda>\lambda_1\ge\rho$, the targets from Lemma~\ref{lem:block} satisfy
\[
 3C\,\frac{\log(1/p)}{\log\kappa}<6C\le6\alpha\log K<cs
\]
for large $K$. Hence $\lambda_2\le\lambda$ for every $\lambda>\lambda_1$, proving equality.

For the upper bound take $\lambda=\rho=b\log K/\sqrt K$ with $cb^2\log(1+\varepsilon)>6\alpha$. Again the chain estimate applies, now with $s\sim(b^2/2)\log^2 K$. For the one-step targets in~\eqref{eq:one}, $\log(1/p)\sim(\log K)/2$ and hence
\[
 3C\,\frac{\log(1/p)}{\log\kappa}
 \le\frac{3\alpha\log^2 K}{\log(1+\varepsilon)}<cs .
\]
Proposition~\ref{prop:local} gives $\lambda_2\le b\log K/\sqrt K$ as required.
\end{proof}

\section{Targeted immunisation}\label{sec:immunisation}
\begin{proof}[Proof of Theorem~\ref{thm:immunisation}]
Put $\pi\coloneqq\PP(X\le K)$ and let $Y$ have the law of $X$ given $X\le K$. By Fernley and Jacob~\cite[Remark~1.7]{FJ}, conditional on retaining $\circ$, $\TT$ is a Galton--Watson tree with offspring count $D\mid Y\sim\operatorname{Bin}(Y,\pi)$. We suppress the dependence of $D$ and the critical values $\lambda_1,\lambda_2$ on $K$. Since $D\le Y$ and $\EE[D\mid Y]=\pi Y$,
\[
 \EE D=\pi\EE Y=\EE[X\mathbf1_{\{X\le K\}}],\qquad
 \EE D^{1+\delta}\le\EE[D Y^\delta]=\pi\EE Y^{1+\delta}
 \le\EE X^{1+\delta}\quad(\delta>0).
\]
Put $\eta\coloneqq\sqrt{1-\pi}$ and fix $x\asymp K$. If $Y=y\ge x/(1-\eta)$, then retaining fewer than $x$ children means losing more than $\eta y$ of them. Applying Markov's inequality to the number of immunised children gives
\begin{align*}
 \PP(D<x\mid Y=y)
 &\le \PP(y-D>\eta y\mid Y=y)\\
 &\le \frac{\EE[y-D\mid Y=y]}{\eta y}
 =\frac{(1-\pi)y}{\eta y}=\eta.
\end{align*}
Averaging over $Y$, using $D\le Y$ for the upper bound and multiplying by $\pi$, we obtain
\[
 (1-\eta)\PP\left(\frac{x}{1-\eta}\le X\le K\right)
 \le \pi\,\PP(D\ge x)\le\PP(x\le X\le K).
\]
It follows from these bounds and the tail assumption that
\begin{align*}
 0\le\PP(x\le X\le K)-\pi\,\PP(D\ge x)
 &\le \eta\PP(X\ge x)+\PP\left(x\le X<\frac{x}{1-\eta}\right)\\
 &=\beta x^{2-\tau}\big(\eta+1-(1-\eta)^{\tau-2}+o(1)\big)
 =o(K^{2-\tau}),
\end{align*}
since $\eta\to0$. As $\pi\to1$ and $\PP(X\ge x)=O(K^{2-\tau})$, we obtain
\begin{equation}\label{eq:movingtail}
 \PP(D\ge x)=\PP(x\le X\le K)+o(K^{2-\tau})
 \qquad (x\asymp K).
\end{equation}
In particular, for every fixed $0<v<1$,
\begin{equation}\label{eq:tail}
 \PP(D\ge vK)\sim \beta(v^{2-\tau}-1)K^{2-\tau}.
\end{equation}
If $\tau>3$, fix $0<\delta<\tau-3$. Then $\sum_{k\ge1}k^\delta\PP(X\ge k)<\infty$ gives $\EE D^{1+\delta}\le\EE X^{1+\delta}<\infty$. Also $\EE D\uparrow\EE X>1$, so $\EE D\ge1+\varepsilon$ eventually for some fixed $\varepsilon>0$. Taking $v=1/2$ and any $\alpha>\tau-2$ in~\eqref{eq:tail}, Theorem~\ref{thm:main} gives the result.

\paragraph{Lower bounds for $5/2<\tau\le3$.}
Put $\ell\coloneqq\log K$. Summing the tail gives $\EE D=O(K^{3-\tau})$ if $\tau<3$ and $\EE D\sim \beta\ell$ if $\tau=3$, since $\EE D=\sum_{k=1}^K\PP(X\ge k)-K\PP(X>K)$. Recall that $B_d=\lambda\sqrt{1+\lambda^2d}\,e^{\lambda^2d}$. Suppose $\lambda^2K\le\ell$ and $0<t\le2$. When $D\le K/8$, we bound the minimum in~\eqref{eq:criterion} by its first term. Using $1-e^{-u}\le u$ and $2\lambda^2D\le\ell/4$ gives
\[
 B_D^2-\lambda^2
 =\lambda^2 e^{2\lambda^2D}(1+\lambda^2D-e^{-2\lambda^2D})
 \le 3D\lambda^4 e^{2\lambda^2D}
 \le 3D\lambda^4 K^{1/4}.
\]
When $D>K/8$, we use the second term and $K<8D$. Thus
\begin{equation}\label{eq:powersplit}
\begin{aligned}
 K\EE\min\{B_D^2-\lambda^2,B_D^t\}
 &\le 3K^{5/4}\lambda^4\EE[D\mathbf1_{\{D\le K/8\}}]
      +8\EE[D B_D^t\mathbf1_{\{D>K/8\}}]\\
 &\le 3\ell^2K^{-3/4}\EE D+8\EE[D B_D^t].
\end{aligned}
\end{equation}
Since $\ell^2K^{-3/4}\EE D=o(1)$, the single estimate $\EE[D B_D^t]=o(1)$ suffices for Lemma~\ref{lem:criterion}. Take $\lambda^2 K=a\ell$ with $0<a<1/2$. Since $e^{a\ell}=K^a$ and $\ell=K^{o(1)}$, the bounds on $\EE D$ give, for $t=1,2$,
\begin{align*}
 \EE[D B_D^t]\le B_K^t\EE D
 &=\left(\frac{a\ell(1+a\ell)}{K}\right)^{t/2}K^{at}\EE D\\
 &\le K^{-t/2+o(1)}K^{at}K^{3-\tau+o(1)}
 =K^{3-\tau+t(a-1/2)+o(1)}.
\end{align*}
For each fixed $0<a<1/2-(3-\tau)/t$, the exponent is negative for large $K$. Lemma~\ref{lem:criterion} therefore rules out global survival for $t=1$ and local survival for $t=2$. In either case $\lambda_t\ge\lambda$, so
\[
 \frac{K\lambda_t^2}{\ell}\ge\frac{K\lambda^2}{\ell}=a
 \qquad\text{for all sufficiently large }K.
\]
Taking the lower limit as $K\to\infty$ and then letting $a\uparrow 1/2-(3-\tau)/t$ gives
\begin{equation}\label{eq:powerlower}
 \liminf_{K\to\infty}\frac{K\lambda_1^2}{\ell}
 \ge\frac12-(3-\tau)=\tau-\frac52,
 \qquad
 \liminf_{K\to\infty}\frac{K\lambda_2^2}{\ell}
 \ge\frac12-\frac{3-\tau}2=\frac{\tau-2}2.
\end{equation}

\paragraph{A common upper bound for $5/2<\tau\le3$.}
Fix $0<\gamma<1/6$ and take
\begin{equation}\label{eq:powerhubs}
 d\coloneqq\lceil(1-\gamma)K\rceil,\qquad
 m\coloneqq\lfloor\gamma K\rfloor,\qquad n\coloneqq d-2m-1.
\end{equation}
Recall that $q_d=\PP(D\ge d)$. Bernoulli's inequality gives $(1-q_d)^m\le 1/(1+m q_d)$, so
\begin{equation}\label{eq:cbound}
 C=-\log(1-(1-q_d)^m)
 \le -\log\left(\frac{m q_d}{1+m q_d}\right)
 =\log\left(1+\frac{1}{m q_d}\right).
\end{equation}
By~\eqref{eq:tail}, $m q_d\asymp K^{3-\tau}$ is bounded away from zero, so $C=O(1)$. At $\lambda=\rho=\sqrt{\ell/K}$ we have
\[
 u=n\lambda^2\sim(1-3\gamma)\ell,\qquad
 s=u+\log\lambda=u+\tfrac12(\log\ell-\ell)\sim(1/2-3\gamma)\ell.
\]
Thus Lemma~\ref{lem:returns} applies. For the one-step targets in~\eqref{eq:one}, $\kappa=\EE D\to\infty$ and $p=e^{-2}(1-e^{-\lambda})\sim e^{-2}\lambda$. Hence
\[
 \log(1/p)=2+\log(1/\lambda)+o(1)
 =2+\tfrac12(\ell-\log\ell)+o(1)\sim\ell/2.
\]
Since $C=O(1)$ and $s\asymp\ell$, we obtain
\[
 3C\,\frac{\log(1/p)}{\log\kappa}
 =O\left(\frac{\ell}{\log\EE D}\right)=o(\ell)=o(s).
\]
Proposition~\ref{prop:local} gives $\lambda_2\le\sqrt{\ell/K}$. Together with~\eqref{eq:powerlower} this proves both orders.

\paragraph{The gap for $5/2<\tau<3$.}
Take $\lambda=\sqrt{a\ell/K}$ with
\[
 \tau-\frac52<a<\frac{\tau-2}2 .
\]
By~\eqref{eq:powerlower}, $\lambda<\lambda_2$ for large $K$. For global survival at this rate we use the branching process construction of Fernley and Jacob~\cite[Section~5.1]{FJ}. Use $d,m,n$ from~\eqref{eq:powerhubs}, choosing $\gamma$ small enough that $(1-3\gamma)a>\tau-5/2$. Put $L\coloneqq K^{\tau-5/2}$. Since $u=n\lambda^2\sim(1-3\gamma)a\ell$ and $u^{2/3}=o(\ell)$, for large $K$ we have
\[
 u-3u^{2/3}=\big((1-3\gamma)a+o(1)\big)\ell
 >(\tau-\tfrac52)\ell=\log L.
\]
Hence $L\le\exp(u-3u^{2/3})$.

Starting from an infected hub $v$, run the process on its star of $n$ private leaves. For each of $m$ other children, test only the first arrow from $v$ to that child during $[2,L]$. The waiting time from time two to the first arrow is exponential of rate $\lambda$ and independent of the star. By~\eqref{eq:star},
\begin{align*}
 \PP(\text{transmission to a given child})
 &=\int_2^L\lambda e^{-\lambda(t-2)}\PP_{F_0}(v\in\xi_t)\,\mathrm dt\\
 &\ge c_1\int_2^L\lambda e^{-\lambda(t-2)}\,\mathrm dt
 =c_1(1-e^{-\lambda(L-2)}).
\end{align*}
Whenever such an arrow infects a hub child, start afresh there, measuring time from its infection. Ignore all other transmissions between stars.

The stars are disjoint and each new hub's descendants are unexamined apart from the hub condition. Thus the hubs reached from a hub root form a Galton--Watson process. Transmissions to siblings can be dependent, but each child's hub status is independent of transmission to it. Since $\lambda L=\sqrt{a\ell}\,K^{\tau-3}\to0$, linearity of expectation gives an offspring mean of at least
\[
 c_1m q_d(1-e^{-\lambda(L-2)})
 \asymp K^{3-\tau}\lambda L
 =\sqrt{a\ell}\longrightarrow\infty,
\]
where we used $m q_d\asymp K^{3-\tau}$ and $1-e^{-\lambda(L-2)}\sim\lambda L$. The root is a hub with positive probability, so $\lambda_1\le\lambda<\lambda_2$ for all sufficiently large $K$.

\paragraph{Equality at $\tau=3$.}
Suppose that along a sequence $K\to\infty$ we can choose $\lambda_1<\lambda<\lambda_2$. By~\eqref{eq:powerlower} and the common upper bound, $\lambda^2 K\asymp\ell$ and $\lambda^2 K\le\ell$.

We choose the hub threshold $d$ to make the chains last long enough, then use global survival to show that there are enough hubs. For Lemma~\ref{lem:returns} we want $s=n\lambda^2+\log\lambda$ much larger than $\ell^{2/3}$, so let $d$ be the unique integer satisfying
\begin{equation}\label{eq:hubthreshold}
 \ell^{3/4}\le d\lambda^2+\log\lambda<\ell^{3/4}+\lambda^2.
\end{equation}
Since $K\lambda^2\asymp\ell$, we have
\[
 d\lambda^2=\ell^{3/4}+\tfrac12\big(\ell-\log(K\lambda^2)\big)
             +O(\lambda^2)\sim\ell/2.
\]
Thus $d\asymp K$, though we do not yet know that $d\le K$.

Take $t\coloneqq\ell^{-3/4}$ so that $B_d^t\sim e$. Indeed, uniformly for $j=O(K)$ we have $t\log(1+j\lambda^2)=O(\ell^{-3/4}\log\ell)=o(1)$. By~\eqref{eq:hubthreshold},
\begin{align*}
 \log B_j^t
 &=t(j\lambda^2+\log\lambda)+\tfrac t2\log(1+j\lambda^2)\\
 &=t(d\lambda^2+\log\lambda)+t\lambda^2(j-d)+o(1)\\
 &=1+t\lambda^2(j-d)+o(1).
\end{align*}
In particular $\log B_K^t\le 1+tK\lambda^2+o(1)=O(\ell^{1/4})$. For fixed $0<v<1$ we also have
\[
 \log B_{\lfloor vd\rfloor}^t
 =1-(1-v)t\lambda^2d+o(1)
 \sim-\frac{1-v}{2}\ell^{1/4}.
\]
Subtracting~\eqref{eq:movingtail} at $vd$ and $d$ gives, even if $d>K$,
\[
 d\,\PP(vd\le D<d)\le d\,\PP(vd\le X<d)+o(1)
 =\beta(v^{-1}-1)+o(1).
\]
Since $\EE D=O(\ell)$,
\begin{align*}
 \EE[D B_D^t\mathbf1_{\{D<d\}}]
 &\le B_{\lfloor vd\rfloor}^t\EE D+B_d^t d\,\PP(vd\le D<d)\\
 &\le o(1)+e \beta(v^{-1}-1).
\end{align*}
Letting $v\uparrow1$ shows that the contribution from $D<d$ is $o(1)$.

Let $c_0$ be as in Lemma~\ref{lem:criterion}. For large $K$ we have $3\ell^2K^{-3/4}\EE D\le c_0/2$ since $\EE D=O(\ell)$. If $\EE[D B_D^t]\le c_0/16$, then~\eqref{eq:powersplit} gives
\[
 K\EE\min\{B_D^2-\lambda^2,B_D^t\}
 \le \frac{c_0}{2}+8\EE[D B_D^t]
 \le \frac{c_0}{2}+8\cdot\frac{c_0}{16}=c_0.
\]
Both conditions in~\eqref{eq:criterion} would then hold. Since $t\le1$, Lemma~\ref{lem:criterion} would give extinction, contradicting $\lambda>\lambda_1$. Thus $\EE[D B_D^t]>c_0/16$. Subtracting the $o(1)$ contribution from $D<d$ and using $B_K^t\le\exp(O(\ell^{1/4}))$, we obtain for large $K$
\[
 \frac{c_0}{32}\le\EE[D B_D^t\mathbf1_{\{D\ge d\}}]\le B_K^t Kq_d,
 \qquad Kq_d=K\PP(D\ge d)\ge\exp(-O(\ell^{1/4})).
\]
In particular $d\le K$. Take $m=\lfloor K/\ell\rfloor$, $n=d-2m-1$ and $\rho=\lambda$ in Proposition~\ref{prop:local}. Since $m\lambda^2\le K\lambda^2/\ell\le1$ and $K\lambda^2\asymp\ell$, \eqref{eq:hubthreshold} gives
\begin{align*}
 s&=d\lambda^2+\log\lambda-(2m+1)\lambda^2
   =\ell^{3/4}+O(1),\\
 u&=s-\log\lambda
   =s+\tfrac12\big(\ell-\log(K\lambda^2)\big)
   \sim\ell/2.
\end{align*}
Since $m\ge K/(2\ell)$ for large $K$, \eqref{eq:cbound} gives
\[
 C\le\log\left(1+\frac{2\ell}{Kq_d}\right)
 \le \log\left(1+2\ell\exp(O(\ell^{1/4}))\right)
 =O(\ell^{1/4}).
\]
Thus Lemma~\ref{lem:returns} applies, and the targets from Lemma~\ref{lem:block} satisfy
\[
 3C\,\frac{\log(1/p)}{\log\kappa}<6C<cs .
\]
Proposition~\ref{prop:local} gives local survival, contradicting $\lambda<\lambda_2$.
\end{proof}

\printbibliography

\subsection*{Statement of AI use}

The author used a large language model (ChatGPT Astra 6.3) during the preparation of this manuscript to aid in the exposition, as well as for proof exploration. All AI-generated suggestions were reviewed, revised, and approved by the author, who takes full responsibility for the content of the manuscript.

\end{document}